\documentclass[11pt,a4paper]{article}
\usepackage[margin=23.5mm]{geometry}
\usepackage[T1]{fontenc}
\usepackage{lmodern}
\usepackage{amsmath,amssymb,amsthm,mathtools}
\usepackage{enumitem,microtype,titlesec,needspace}
\usepackage[hidelinks]{hyperref}
\allowdisplaybreaks[2]
\setlist[enumerate]{leftmargin=2.2em,itemsep=0.15em,topsep=0.25em}
\numberwithin{equation}{section}
\titleformat{\section}{\normalfont\large\bfseries}{\thesection.}{0.7em}{}
\newtheoremstyle{clean}{6pt}{6pt}{\itshape}{}{\bfseries}{.}{0.5em}{}
\newtheoremstyle{cleandef}{6pt}{6pt}{\normalfont}{}{\bfseries}{.}{0.5em}{}
\theoremstyle{clean}
\newtheorem{theorem}{Theorem}[section]
\newtheorem{proposition}[theorem]{Proposition}
\newtheorem{lemma}[theorem]{Lemma}
\newtheorem{corollary}[theorem]{Corollary}
\theoremstyle{cleandef}
\newtheorem{definition}[theorem]{Definition}
\newtheorem{example}[theorem]{Example}
\newtheorem{remark}[theorem]{Remark}
\newcommand{\C}{\mathbb C}
\newcommand{\R}{\mathbb R}
\newcommand{\PSH}{\operatorname{PSH}}
\newcommand{\ddc}{dd^c}
\newcommand{\BB}{\mathbb B}
\newcommand{\vol}{dV_{2n}}
\renewcommand{\Cap}{\operatorname{Cap}}
\begin{document}
\large
\title{Continuous Dirichlet solvability for complex Monge--Amp\`ere\\
measures on bounded domains in $\C^n$}
\author{Dao Huy Hoang$^{1}$, Nguyen Quang Dieu$^{2}$, Tang Van Long$^{2}$
and Tran Duc Hieu$^{3}$\\[4pt]
\small $^{1}$ Maya School, Vietnam\\
\small $^{2}$ Department of Mathematics, Hanoi National University of
Education, Hanoi, Vietnam\\
\small $^{3}$ Hanoi-Amsterdam High School for the Gifted, Hanoi, Vietnam\\[2pt]
\small E-mail: daohuyhoang.toan@mayaschool.edu.vn,
ngquang.dieu@hnue.edu.vn,\\
\small tvlong@hnue.edu.vn (corresponding author), tranduchieu@hnams.edu.vn}
\date{}
\maketitle

\renewcommand{\thefootnote}{}
\renewcommand{\thefootnote}{\arabic{footnote}}
\setcounter{footnote}{0}

\begin{abstract}
We study continuity of solutions to the Dirichlet problem
$(\ddc u)^n=\mu$, $u|_{\partial D}=f$, on bounded domains in $\C^n$ for
positive Radon measures $\mu$ that may be singular or of infinite mass.
Bounded solvability is characterized by plurisubharmonic peak functions
whose Monge--Amp\`ere measures dominate $\mu$, and it is shown to be a
local property at the boundary. When a compact group of automorphisms
acts on the domain with continuous invariant plurisubharmonic functions,
the solutions are continuous whenever the variation of $\mu$ along the
group is controlled by small zero-boundary potentials. This covers
non-invariant measures to which the Dini criterion of Ko\l odziej and
Nguyen does not apply. We also obtain stability results, a radial mass
criterion on the ball and applications to Reinhardt domains.
\end{abstract}

\section{Introduction}
The Dirichlet problem for the complex Monge--Amp\`ere operator goes back
to Bedford and Taylor \cite{BedfordTaylor}, who solved it on strictly
pseudoconvex domains for continuous densities and later introduced the
relative capacity \cite{BedfordTaylor82}. Ko\l odziej obtained bounded
and continuous solutions for measures dominated by capacity, in
particular for $L^p$ densities with $p>1$ \cite{Kolodziej96,Kolodziej98},
and proved the subsolution theorem: a bounded solution exists as soon
as a bounded subsolution does \cite{Kolodziej}. \AA hag and Czy\'z
\cite{AhagCzyz} extended this theorem, in the form of ordered barriers,
to arbitrary positive Radon measures on hyperconvex domains. Cegrell
\cite{Cegrell04} described the general domain of definition of the
operator, and Demailly \cite{Demailly93} defined it for plurisubharmonic
functions whose unbounded locus is compact. H\"older continuity of
solutions was studied by Guedj, Ko\l odziej and Zeriahi \cite{GKZ08} and
Charabati \cite{Charabati15} for $L^p$ densities, and by N.C.~Nguyen for
measures with a H\"older continuous subsolution \cite{NguyenHolder}.
Whether a continuous subsolution always yields a continuous solution is
the continuous-subsolution problem; Ko\l odziej and Nguyen gave a
sufficient Dini-type condition and a capacity criterion
\cite{KolodziejNguyen,KolodziejNguyen23}. Stability of solutions was
obtained by Cegrell and Ko\l odziej \cite{CegrellKolodziej} for measures
of finite mass and by Xing \cite{Xing08} under domination by an
arbitrary measure vanishing on pluripolar sets. On the side of the
domain, Sibony \cite{Sibony} characterized $B$-regular domains, on
which the Perron--Bremermann envelope of continuous data is continuous,
by plurisubharmonic peak functions; see \cite{DieuDungHung05} for
Reinhardt domains and \cite{Nilsson} for unbounded data.

Let $D\Subset\C^n$ be a domain and let $\mu$ be a positive Radon measure
on $D$. We use the normalization
\begin{equation}\label{eq:normalization}
 d^c=\frac{i}{2\pi}(\bar\partial-\partial),\qquad
 \ddc=\frac{i}{\pi}\partial\bar\partial,
\end{equation}
so that $(\ddc\log|z|)^n$ is the Dirac mass at the origin.

\begin{definition}\label{def:Bmu}
Let $D\Subset\C^n$ be a domain and let $\mu$ be a positive Radon
measure on $D$.
\begin{enumerate}[label={\rm(\roman*)}]
\item $(D,\mu)$ is \emph{$B_\mu$-regular} if, for every real-valued
$f\in C(\partial D)$, there exists $u_{f,\mu}\in\PSH(D)\cap C(\bar D)$
such that
\[
 (\ddc u_{f,\mu})^n=\mu\quad\text{in }D,
 \qquad u_{f,\mu}|_{\partial D}=f.
\]
\item $(D,\mu)$ is \emph{weakly $B_\mu$-regular} if, for every
real-valued $f\in C(\partial D)$, there exists $u\in\PSH(D)$ such that
\[
 (\ddc u)^n=\mu\quad\text{in }D,
 \qquad \lim_{D\ni z\to\xi}u(z)=f(\xi)\quad(\xi\in\partial D).
\]
\end{enumerate}
\end{definition}

In (ii), $u$ is bounded near $\partial D$, so $(\ddc u)^n$ is defined by
\cite{Demailly93}. Clearly (i) implies (ii). Between them lies
\emph{bounded Dirichlet solvability}, where the solutions in (ii) are
bounded; such solutions are unique by the comparison principle, and we
denote them by $u_{f,\mu}$. On $B$-regular domains these notions
correspond to compliance and continuous compliance in the sense of
Nilsson \cite[Definition~2]{Nilsson}. The converse of (i)$\Rightarrow$(ii)
fails already in dimension one.

\begin{example}\label{ex:weaknotstrong}
Let $D$ be the unit disc in $\C$, let $\mu=\delta_0$, and for
$f\in C(\partial D)$ let $P[f]$ be its Poisson integral. Then
$u:=\log|z|+P[f]$ is subharmonic, $\ddc u=\delta_0$, and $u(z)\to f(\xi)$
as $z\to\xi\in\partial D$. Thus $(D,\delta_0)$ is weakly
$B_{\delta_0}$-regular. It is not $B_{\delta_0}$-regular, since a
continuous solution would be bounded, and the Laplacian of a bounded
subharmonic function does not charge points. In every dimension,
Proposition~\ref{prop:counterexample} below provides measures with
bounded but discontinuous solutions.
\end{example}

Weak $B_\mu$-regularity will be developed in a separate paper; here we
work with bounded solutions. Measures that are singular with respect to
Lebesgue measure or have infinite mass occur naturally, for instance as
Monge--Amp\`ere measures of truncated logarithmic potentials, carried by
pseudohyperbolic spheres, and as volume forms with weights blowing up
at the boundary.

The paper is organized as follows. In Section~2 we show that bounded
solvability on a $B$-regular domain is equivalent to the existence of
weak $\mu$-peaks at all boundary points (Theorem~\ref{thm:continuousfour}),
and that it is a local property at the boundary
(Theorem~\ref{thm:localization}). A comparison lemma with two error
potentials (Lemma~\ref{lem:errorcomparison}) yields sharp stability
estimates, and Proposition~\ref{prop:counterexample} shows that bounded
solutions may be discontinuous. Section~3 contains the main result,
Theorem~\ref{prop:orbitreg}: if a compact group acts on $D$ with
continuous bounded invariant plurisubharmonic functions, the solution is
continuous whenever the variation of $\mu$ along the group is dominated
by Monge--Amp\`ere measures of small zero-boundary potentials. The proof
combines the comparison of a solution with its holomorphic transforms,
used by Bedford and Taylor \cite[Section~6]{BedfordTaylor}, with Haar
averaging. Example~\ref{ex:loglog} gives measures covered by this
theorem but not by the Dini criterion of \cite{KolodziejNguyen}.
Section~4 deals with stability, based on Xing's theorem
\cite{Xing08}. Theorem~\ref{thm:uniformorbitstability} proves uniform
convergence of solutions for weights with a common modulus along a
compact group; it applies on the ball and, away from the coordinate
hyperplanes, on Reinhardt domains. Section~5 treats
Reinhardt domains: a toric criterion, a radial mass criterion on the
ball (Theorem~\ref{thm:radial}), its invariance under branched power
maps (Remark~\ref{rem:branched}), and sharp solvability thresholds.

\section{Bounded subsolutions and boundary criteria}
Recall that a bounded domain $D$ is $B$-regular if every
$f\in C(\partial D)$ is the boundary value of a function in
$\PSH(D)\cap C(\bar D)$. For $f\in C(\partial D)$ denote by
\[
 PB_f:=\sup\Bigl\{u\in\PSH(D):\
 \limsup_{z\to\xi}u(z)\leq f(\xi)\ \text{for all }\xi\in\partial D\Bigr\}
\]
the Perron--Bremermann envelope of $f$. If $D$ is $B$-regular, then
$PB_f\in\PSH(D)\cap C(\bar D)$, $PB_f|_{\partial D}=f$ and
$(\ddc PB_f)^n=0$. A \emph{weak plurisubharmonic peak} at
$\xi\in\partial D$ is a negative function $u\in\PSH(D)$ such that
\begin{equation}\label{eq:weakpeak}
 \lim_{D\ni z\to\xi}u(z)=0,\qquad
 \limsup_{D\ni z\to\eta}u(z)<0
 \quad(\eta\in\partial D\setminus\{\xi\}).
\end{equation}
By Sibony's characterization, a bounded domain is $B$-regular if and
only if every boundary point admits such a peak
\cite{Sibony,DieuDungHung05,DieuHung}; moreover, every $B$-regular
domain is hyperconvex \cite{Sibony}. For $\xi\in\partial D$ we shall
use the boundary function $f_\xi(\eta):=-|\eta-\xi|^2$.

Throughout, a bounded function on $D$ is said to have zero boundary
values if its limit is zero at every boundary point. By compactness of
$\partial D$, the convergence to zero is then uniform as the distance
to $\partial D$ tends to zero. We shall repeatedly use the following standard
facts on bounded plurisubharmonic functions $u,w$ on a bounded domain
\cite{BedfordTaylor,BedfordTaylor82}.
\begin{itemize}
	\item The comparison principle:
if $\liminf\limits_{z\to\partial D}(u-w)(z)\geq0$ and
$(\ddc u)^n\leq(\ddc w)^n$, then $w\leq u$ in $D$.
\item  $(\ddc(u+w))^n\geq(\ddc u)^n+(\ddc w)^n.$
\end{itemize}
To incorporate the prescribed measure into the classical peak
condition, we use the following definition.

\begin{definition}\label{def:peaks}
A \emph{weak $\mu$-peak} at $\xi\in\partial D$ is a bounded function
$u_\xi\in\PSH(D)$ such that $u_\xi<0$ on $D$, \eqref{eq:weakpeak} holds,
and $(\ddc u_\xi)^n\geq\mu$. It is a \emph{continuous $\mu$-peak} if,
in addition, $u_\xi\in C(\bar D)$ and $u_\xi<0$ on
$\bar D\setminus\{\xi\}$.
\end{definition}

The peak condition is equivalent to the existence of a single bounded
subsolution.

\begin{theorem}\label{thm:continuousfour}
Let $D\Subset\C^n$ be a domain and let $\mu$ be a positive Radon
measure on $D$. Consider the following conditions.
\begin{enumerate}[label={\rm(\roman*)}]
\item $(D,\mu)$ is $B_\mu$-regular.
\item $D$ is $B$-regular and there exists $v\in\PSH(D)\cap L^\infty(D)$
with zero boundary values such that $(\ddc v)^n\geq\mu$.
\item Every $\xi\in\partial D$ admits a weak $\mu$-peak.
\end{enumerate}
Then \textup{(i)}$\Rightarrow$\textup{(ii)}$\Leftrightarrow$\textup{(iii)}.
Moreover, \textup{(ii)} is equivalent to each of the following conditions.
\begin{enumerate}[label={\rm(\alph*)}]
\item For every $f\in C(\partial D)$ there exists a bounded
$u\in\PSH(D)$ with $(\ddc u)^n=\mu$ and
$\lim_{z\to\xi}u(z)=f(\xi)$ for all $\xi\in\partial D$.
\item $D$ is $B$-regular and there exists a bounded $u\in\PSH(D)$ with
continuous boundary values such that $(\ddc u)^n\geq\mu$.
\end{enumerate}
If these conditions hold, then, for every $f\in C(\partial D)$ and
every $v$ as in \textup{(ii)},
\begin{equation}\label{eq:mainbarriers}
 v+PB_f\leq u_{f,\mu}\leq PB_f\quad\text{in }D.
\end{equation}
\end{theorem}
\begin{proof}
The implication (i)$\Rightarrow$(a) is obvious. Assume (a), fix
$\xi\in\partial D$, and let $u$ be the bounded solution with boundary
values $f_\xi$. Since these values are nonpositive, $u\leq0$ by the
maximum principle. Moreover, $u<0$ in $D$, because a plurisubharmonic
function attaining its maximum at an interior point of a domain is
constant, whereas $f_\xi\not\equiv0$. Thus $u$ is a weak
plurisubharmonic peak at $\xi$, and $D$ is $B$-regular by Sibony's
characterization. The solution with zero boundary values satisfies (ii)
with equality. In particular, (i) implies (ii).

Assume (ii) and fix $\xi\in\partial D$. As above, $v\leq0$ and
$PB_{f_\xi}<0$ in $D$. Hence $u_\xi:=v+PB_{f_\xi}$ is a negative bounded
plurisubharmonic function with limit $0$ at $\xi$ and limit
$f_\xi(\eta)<0$ at every $\eta\neq\xi$, and
$(\ddc u_\xi)^n\geq(\ddc v)^n\geq\mu$. This proves (iii).

Conversely, assume (iii) and choose a weak $\mu$-peak $u_\xi$ at each
$\xi\in\partial D$. These functions are weak plurisubharmonic peaks,
so $D$ is $B$-regular. Put
\[
 v:=\Bigl(\sup_{\xi\in\partial D}u_\xi\Bigr)^*.
\]
By Choquet's lemma there is a countable subfamily with the same
regularized supremum. Adding to it a fixed peak $u_{\xi_0}$ and taking
finite maxima, we obtain an increasing sequence $(v_j)$ with
$u_{\xi_0}\leq v_j\leq0$ such that $v_j\uparrow v$ outside a pluripolar
set. The Bedford--Taylor--Demailly maximum inequality
(see \cite[Lemma~3.1]{Nilsson}) states that, for locally bounded
plurisubharmonic $u',w'$,
\[
 (\ddc\max\{u',w'\})^n\geq
 \mathbf 1_{\{u'\geq w'\}}(\ddc u')^n+\mathbf 1_{\{u'<w'\}}(\ddc w')^n.
\]
Hence the maximum of two bounded $\mu$-subsolutions is again a
$\mu$-subsolution, and by induction $(\ddc v_j)^n\geq\mu$. Since the
$v_j$ are uniformly bounded, the monotone convergence theorem of
Bedford and Taylor shows that $(\ddc v_j)^n\to(\ddc v)^n$ weakly;
therefore $(\ddc v)^n\geq\mu$. Finally, $u_\eta\leq v\leq0$ for every
$\eta\in\partial D$, so $v$ has zero boundary values, and (ii) holds.

Assume again (ii) and let $f\in C(\partial D)$. Then
\[
 (\ddc PB_f)^n=0\leq\mu\leq(\ddc(v+PB_f))^n,\qquad v+PB_f\leq PB_f.
\]
Since $D$ is hyperconvex, the subsolution theorem of Ko\l odziej
\cite{Kolodziej}, in the form for ordered barriers due to \AA hag and
Czy\'z \cite[Theorem~3.2]{AhagCzyz}, provides a solution $u$ of
$(\ddc u)^n=\mu$ with $v+PB_f\leq u\leq PB_f$. This version applies to
arbitrary positive Radon measures satisfying the above domination, even
when $\mu(D)=\infty$. Since $v$ has zero boundary values, the
inequalities show that $u$ is bounded and has boundary limits $f$; thus
(a) holds. Uniqueness follows from the comparison principle. For any
$v$ as in (ii), the comparison principle yields $v+PB_f\leq u_{f,\mu}$,
and $u_{f,\mu}\leq PB_f$ by the definition of the envelope; this is
\eqref{eq:mainbarriers}.

Clearly (ii) implies (b). Conversely, if $u$ is as in (b) with boundary
values $g\in C(\partial D)$, then $u+PB_{-g}$ has zero boundary values
and $(\ddc(u+PB_{-g}))^n\geq(\ddc u)^n\geq\mu$, which is (ii).
\end{proof}

Condition (a) is bounded Dirichlet solvability; it implies weak
$B_\mu$-regularity. Since the bounded solution $u_{f,\mu}$ has boundary
limits $f$, it belongs to $C(\bar D)$ as soon as it is continuous in
$D$. Thus $B_\mu$-regularity is precisely bounded Dirichlet solvability
together with interior continuity of the solutions.

In condition (iii) the peaks at different boundary points are not
required to be related in any way, and their norms need not be
uniformly bounded. This makes bounded Dirichlet solvability a local
property at the boundary, once a global bounded subsolution is
available.

\begin{theorem}\label{thm:localization}
Let $D\Subset\C^n$ be a $B$-regular domain and let $\mu$ be a positive
Radon measure on $D$. Then the Dirichlet problem for $\mu$ has bounded
solutions for all continuous boundary data, that is, condition
\textup{(a)} of Theorem~\ref{thm:continuousfour} holds, if and only if
the following two conditions hold.
\begin{enumerate}[label={\rm(\roman*)}]
\item There exists $\varphi\in\PSH(D)\cap L^\infty(D)$ with
$(\ddc\varphi)^n\geq\mu$.
\item Every $\xi\in\partial D$ has an open neighbourhood $U$ for which
there is a bounded function $v\in\PSH(D\cap U)$ such that $v\leq0$,
$(\ddc v)^n\geq\mu$ on $D\cap U$, and $\lim_{D\ni z\to\xi}v(z)=0$.
\end{enumerate}
\end{theorem}
\begin{proof}
If condition (a) of Theorem~\ref{thm:continuousfour} holds, then
$u_{0,\mu}$ satisfies (i),
and its restriction to $D\cap U$ satisfies (ii) for every $U$.
Conversely, assume (i) and (ii), fix $\xi\in\partial D$, and let $U$,
$v$ be as in (ii); shrinking $U$, we may assume that $U=B(\xi,r)$.
Replacing $\varphi$ by $\varphi-\sup_D\varphi$, we may also assume
$\varphi\leq0$, and we put $M:=\|\varphi\|_\infty$. The function
$H:=PB_{f_\xi}$ is continuous on $\bar D$ and negative on
$\bar D\setminus\{\xi\}$, so
\[
 \delta:=-\max\{H(z):\ z\in\bar D,\ |z-\xi|\geq r/2\}>0.
\]
Choose a constant $A\geq(M+1)/\delta$ and define
\[
 u:= \begin{cases} \max\{v+AH,\ \varphi-1\}\  & \text{ on }D\cap U,\\
 \varphi-1\ & \text{ on }D\setminus U.
\end{cases}
\]
On $D\cap\{r/2\leq|z-\xi|<r\}$ we have
$v+AH\leq-A\delta\leq-M-1\leq\varphi-1$, so $u=\varphi-1$ there, and
$u$ is plurisubharmonic on $D$. Both $v+AH$ and $\varphi-1$ are
$\mu$-subsolutions on $D\cap U$, so the maximum inequality recalled in
the proof of Theorem~\ref{thm:continuousfour} yields
$(\ddc u)^n\geq\mu$ on $D\cap U$; on the open set
$D\setminus\overline{B(\xi,r/2)}$ we have $u=\varphi-1$, and locality
yields the same inequality there. The function $u$ is bounded and
satisfies $u\leq\max\{AH,-1\}<0$ in $D$. As $z\to\xi$, we have
$v(z)+AH(z)\to0$ while $\varphi-1\leq-1$, so $u(z)\to0$, and for
$\eta\in\partial D\setminus\{\xi\}$ we have
\[
 \limsup_{z\to\eta}u(z)\leq\max\{Af_\xi(\eta),-1\}<0 .
\]
Thus $u$ is a
weak $\mu$-peak at $\xi$, and Theorem~\ref{thm:continuousfour} yields
condition (a).
\end{proof}

The local barriers in (ii) cannot, in general, be added to produce a
global zero-boundary subsolution, since each of them may be strictly
negative near other boundary points. The passage from peaks to a single
subsolution in Theorem~\ref{thm:continuousfour}, through the
regularized supremum of an arbitrary family of peaks, is what makes the
localization possible. The following example illustrates this.

\begin{example}\label{ex:spsintersection}
Let $D_1,\dots,D_m\Subset\C^n$ be smoothly bounded strictly
pseudoconvex domains with defining functions $\rho_k$, strictly
plurisubharmonic near $\overline{D_k}$. Let $D$ be a connected component
of $D_1\cap\dots\cap D_m$, let $0<s_k<n+1$, and put
\[
 \mu:=\sum_{k=1}^m(-\rho_k)^{-s_k}\,\vol\quad\text{on }D.
\]
The domain $D$ is in general neither smooth nor strictly pseudoconvex,
and $\mu(D)=\infty$ as soon as $s_k\geq1$ and $\partial D$ contains a
nonempty relatively open subset of $\partial D_k$. We claim that
$(D,\mu)$ is $B_\mu$-regular.

First, $D$ is $B$-regular. Indeed, every $\xi\in\partial D$ lies on
some $\partial D_k$, since otherwise $\xi$ would belong to the open set
$D_1\cap\dots\cap D_m$ and hence to its component $D$; and a continuous plurisubharmonic peak function of
$D_k$ at $\xi$, restricted to $D$, is a weak plurisubharmonic peak at
$\xi$ for $D$, since $\partial D\setminus\{\xi\}\subset\overline{D_k}\setminus\{\xi\}$.

Next, put $r_k:=-\rho_k$ and $v_k:=-C\,r_k^{\alpha_k}$, where
$0<\alpha_k<1$ satisfies $1+n(1-\alpha_k)\geq s_k$. Then $v_k$ is
continuous and plurisubharmonic on $\overline{D_k}$, vanishes on
$\partial D_k$, and
\[
 \ddc v_k=C\alpha_k\,r_k^{\alpha_k-1}\ddc\rho_k
 +C\alpha_k(1-\alpha_k)\,r_k^{\alpha_k-2}\,d\rho_k\wedge d^c\rho_k .
\]
Since $\rho_k$ is strictly plurisubharmonic and $d\rho_k\neq0$ near
$\partial D_k$, the second term yields
$(\ddc v_k)^n\geq c\,r_k^{-(1+n(1-\alpha_k))}\vol$ near $\partial D_k$,
and the first one a positive lower bound elsewhere. Choosing $C$ large,
we obtain
\[
 (\ddc v_k)^n\geq r_k^{-s_k}\,\vol\quad\text{on }D_k .
\]
Hence $\varphi:=\sum_kv_k|_D$ satisfies condition (i) of
Theorem~\ref{thm:localization}.

Fix $\xi\in\partial D$, let $J:=\{k:\xi\in\partial D_k\}$, choose
$k_0\in J$, and let $U$ be a ball around $\xi$ whose closure does not
meet $\partial D_k$ for $k\notin J$. Then $r_k$ is bounded below on
$D\cap U$ for $k\notin J$, so the corresponding densities are bounded
there, and for a large constant $A$ the function
\[
 v:=\sum_{k\in J}v_k+A\rho_{k_0}
\]
is plurisubharmonic and nonpositive on $D\cap U$, tends to $0$ at
$\xi$, and satisfies $(\ddc v)^n\geq\mu$ on $D\cap U$. Thus condition
(ii) of Theorem~\ref{thm:localization} holds, and bounded solvability
follows. Since the density of $\mu$ is continuous in $D$,
Proposition~\ref{prop:continuousdensity} below yields
$B_\mu$-regularity. Note that $\varphi$ itself does not have zero
boundary values: at a point $\xi\in\partial D_1\cap D_2$, for instance,
$v_2(\xi)<0$.
\end{example}

The next comparison estimate allows two different error potentials and
requires no absolute continuity of the measures.

\begin{lemma}\label{lem:errorcomparison}
Let $D\Subset\C^n$ be a $B$-regular domain, and let $\mu,\nu$ be
positive Radon measures on $D$. Suppose that $\nu$ admits a bounded
zero-boundary subsolution, and that $w_1,w_2\in\PSH(D)\cap L^\infty(D)$
have zero boundary values and satisfy
\[
 \mu\leq\nu+(\ddc w_1)^n,\qquad \nu\leq\mu+(\ddc w_2)^n.
\]
Then $\mu$ admits a bounded zero-boundary subsolution, and for all
$f,h\in C(\partial D)$,
\[
 \delta:=\|f-h\|_{C(\partial D)},\qquad u_{h,\nu}+w_1-\delta\leq u_{f,\mu}\leq u_{h,\nu}-w_2+\delta
 \quad\text{in }D.
\]
In particular,
\begin{equation}\label{eq:directerrorbound}
 \|u_{f,\mu}-u_{h,\nu}\|_{L^\infty(D)}
 \leq\delta+\max\{\|w_1\|_\infty,\|w_2\|_\infty\}.
\end{equation}
\end{lemma}
\begin{proof}
If $v$ is a bounded zero-boundary subsolution for $\nu$, then
\[
 (\ddc(v+w_1))^n\geq\nu+(\ddc w_1)^n\geq\mu,
\]
so $v+w_1$ is one for
$\mu$. Put $u:=u_{f,\mu}$ and $V:=u_{h,\nu}$. Then
\[
 (\ddc(V+w_1))^n\geq\nu+(\ddc w_1)^n\geq\mu=(\ddc u)^n.
\]
At the boundary, $V+w_1-\delta$ tends to $h-\delta\leq f$, so the
comparison principle yields $V+w_1-\delta\leq u$ in $D$. Interchanging
the roles of the measures and using $w_2$, we obtain
$u+w_2-\delta\leq V$. Since $w_1,w_2\leq0$, these two inequalities
imply \eqref{eq:directerrorbound}.
\end{proof}

The coefficient $1$ in front of the error norms in
\eqref{eq:directerrorbound} cannot be decreased. Indeed, take $\nu=0$,
$\mu=(\ddc w)^n$ for a nonzero bounded zero-boundary potential $w$,
$f=h=0$, $w_1=w$ and $w_2=0$; then $u_{0,\mu}=w$ and $u_{0,0}=0$.

To apply Lemma~\ref{lem:errorcomparison} to perturbations with bounded
densities, we use a strictly plurisubharmonic exhaustion. On a
$B$-regular domain $D$ set
\begin{equation}\label{eq:strictbase}
 \rho_D:=|z|^2+PB_{-|z|^2},\qquad \omega_0:=\ddc|z|^2.
\end{equation}
Then $\rho_D\in\PSH(D)\cap C(\bar D)$ vanishes on $\partial D$, and
$\rho_D<0$ in $D$ by the maximum principle. Since $\rho_D-|z|^2$ is
plurisubharmonic, $\ddc\rho_D\geq\omega_0$ and
$(\ddc\rho_D)^n\geq\omega_0^n$. Consequently, if $v$ is a bounded
zero-boundary subsolution for $\mu$ and $t\geq0$, then $v+t\rho_D$ is
a zero-boundary subsolution with
\[
 \ddc(v+t\rho_D)\geq t\omega_0,\qquad
 (\ddc(v+t\rho_D))^n\geq\mu+t^n\omega_0^n,
\]
and it is continuous on $\bar D$ whenever $v$ is. Thus a subsolution
can be made strictly plurisubharmonic without changing its boundary
values, and a bounded-density perturbation can be absorbed in the same
way.

\begin{corollary}\label{cor:boundedperturbation}
Let $D\Subset\C^n$ be a $B$-regular domain, let $M\geq0$, and let
$\mu,\nu$ be positive Radon measures on $D$ such that
\[
 \mu\leq\nu+M\omega_0^n,\qquad \nu\leq\mu+M\omega_0^n.
\]
Then $\mu$ admits a bounded zero-boundary subsolution if and only if
$\nu$ does. In this case, for every $f\in C(\partial D)$,
\[
 \|u_{f,\mu}-u_{f,\nu}\|_{L^\infty(D)}\leq M^{1/n}\|\rho_D\|_{L^\infty(D)}.
\]
\end{corollary}
\begin{proof}
Put $t:=M^{1/n}$. Since $(\ddc(t\rho_D))^n\geq M\omega_0^n$, the
hypotheses of Lemma~\ref{lem:errorcomparison} hold with
$w_1=w_2=t\rho_D$, in both orders of the measures. The lemma yields
both assertions.
\end{proof}

The two-sided formulation avoids the difference of two measures of
possibly infinite mass; when this difference is defined, the hypothesis
reads $|\mu-\nu|\leq M\omega_0^n$. The estimate is sharp on the unit
ball: for $D=\BB^n$, $f=0$, $\mu=0$ and $\nu=t^n\omega_0^n$ we have
$\rho_D=|z|^2-1$, $u_{0,\mu}=0$ and $u_{0,\nu}=t\rho_D$, so equality
holds for every $t>0$.

The comparison estimate also permits passage to the limit in a
sequence of measures when the errors in both directions have small
potentials.

\begin{corollary}\label{cor:vanishingerrors}
Let $D\Subset\C^n$ be a domain, let $\mu_j$ be positive
Radon measures such that $(D,\mu_j)$ is $B_{\mu_j}$-regular, and let
$\mu$ be a positive Radon measure on $D$. Suppose that there are
bounded zero-boundary functions $w_j,\widetilde w_j\in\PSH(D)$ such that
\[
 \mu\leq\mu_j+(\ddc w_j)^n,\qquad
 \mu_j\leq\mu+(\ddc\widetilde w_j)^n,\qquad
 \varepsilon_j:=\max\{\|w_j\|_\infty,\|\widetilde w_j\|_\infty\}\to0.
\]
Then $(D,\mu)$ is $B_\mu$-regular, and
\[
 \|u_{f,\mu_j}-u_{f,\mu}\|_{C(\bar D)}\leq\varepsilon_j
\]
for every
$f\in C(\partial D)$.
\end{corollary}
\begin{proof}
For each $j$, the function $u_{0,\mu_j}$ is a bounded zero-boundary
subsolution for $\mu_j$. Lemma~\ref{lem:errorcomparison}, applied with
$\nu=\mu_j$, $w_1=w_j$ and $w_2=\widetilde w_j$, shows that $\mu$
admits such a subsolution as well and that
\[
 \|u_{f,\mu_j}-u_{f,\mu}\|_{L^\infty(D)}\leq\varepsilon_j.
\]
Thus the
functions $u_{f,\mu_j}\in C(\bar D)$ converge uniformly on $D$ to
$u_{f,\mu}$. Since they all have the boundary values $f$, the
convergence is uniform on $\bar D$, and $u_{f,\mu}\in C(\bar D)$.
\end{proof}

The gap between conditions (i) and (ii) in
Theorem~\ref{thm:continuousfour} cannot be closed without further
restrictions on the measure. The following construction uses truncated
logarithmic potentials with poles approaching the origin.

\begin{proposition}\label{prop:counterexample}
For every $n\geq1$ there is a positive Radon measure $\mu$ on $\BB^n$
such that every boundary point admits a weak $\mu$-peak, but
$(\BB^n,\mu)$ is not $B_\mu$-regular. More precisely, one can choose
$\mu=(\ddc v)^n$, where $v\in\PSH(\BB^n)\cap L^\infty(\BB^n)$ has zero
boundary values and is discontinuous at the origin.
\end{proposition}
\begin{proof}
For $a\in\BB^n$ let $\varphi_a$ be the standard automorphism of
$\BB^n$ interchanging $a$ and $0$. It satisfies
\[
 1-|\varphi_a(z)|^2
 =\frac{(1-|a|^2)(1-|z|^2)}{|1-\langle z,a\rangle|^2}.
\]
Set $a_j:=2^{-j}e_1$ and $\epsilon_j:=2^{-j-4}$ for $j\geq2$. Choose
$r_j\in(0,1)$ so small that the pseudohyperbolic balls
$E_j:=\{z\in\BB^n:|\varphi_{a_j}(z)|<r_j\}$ are pairwise disjoint and
do not contain $0$, and then choose $c_j\in(0,\epsilon_j]$ with
$c_j|\log r_j|\leq\epsilon_j$. The functions
\[
 u_j:=\max\{c_j\log|\varphi_{a_j}|,-1\}
\]
are continuous and plurisubharmonic on $\BB^n$, with $-1\leq u_j\leq0$
and zero boundary values. Outside $E_j$ we have
$u_j\geq c_j\log r_j\geq-\epsilon_j$. Since the sets $E_j$ are
disjoint, at each point at most one of the $u_j$ is smaller than the
corresponding $-\epsilon_j$, and that one is at least $-1$. Hence the
decreasing partial sums of $\sum_ju_j$ are bounded below by
$-1-\sum_{j\geq2}\epsilon_j$, and
\[
 v:=\sum_{j=2}^{\infty}u_j\in\PSH(\BB^n)\cap L^\infty(\BB^n).
\]
As no $E_j$ contains $0$, we obtain $v(0)\geq-\sum_{j\geq2}\epsilon_j>-\frac14$,
whereas $v(a_j)\leq u_j(a_j)=-1$. Since $a_j\to0$, the function $v$ is
discontinuous at the origin.

The convergence of the series need not be uniform in the interior, so
the boundary values have to be checked separately. Since $|a_j|\leq\frac14$,
the identity above yields a constant $C$, independent of $j$, such that
$-\log|\varphi_{a_j}(z)|\leq C(1-|z|^2)$ for $|z|$ sufficiently close to
$1$. Using $u_j\geq c_j\log|\varphi_{a_j}|$ and $\sum_jc_j<\infty$, we
get
\[
 0\leq-v(z)\leq C(1-|z|^2)\sum_{j\geq2}c_j\longrightarrow0
 \quad\text{as }|z|\to1.
\]
Put $\mu:=(\ddc v)^n$. For $\xi\in\partial\BB^n$, the function
$u_\xi:=v+\operatorname{Re}\langle z,\xi\rangle-1$ satisfies
$(\ddc u_\xi)^n=\mu$, and the added pluriharmonic term is strictly
negative on $\overline{\BB^n}\setminus\{\xi\}$; thus $u_\xi$ is a weak
$\mu$-peak at $\xi$. On the other hand, by the comparison principle $v$
is the unique bounded zero-boundary solution for $\mu$, and its
discontinuity at $0$ excludes a continuous one.
\end{proof}

For $n=1$ the measure $\mu$ is singular with respect to area measure:
each $\ddc u_j$ is carried by the circle
$\{|\varphi_{a_j}|=e^{-1/c_j}\}$, and $\ddc v=\sum_j\ddc u_j$ in the
sense of distributions.

\begin{remark}\label{rem:interior_test}
The weak peaks in condition (iii) of Theorem~\ref{thm:continuousfour}
may be strengthened to continuous $\mu$-peaks. Their existence at every
boundary point is equivalent to $D$ being $B$-regular together with the
existence of
\[
 v\in\PSH(D)\cap C(\bar D),\qquad v|_{\partial D}=0,\qquad
 (\ddc v)^n\geq\mu.
\]
Indeed, continuous $\mu$-peaks are weak plurisubharmonic peaks, so $D$
is $B$-regular; if $u$ is one such peak, then $v:=u+PB_{-u|_{\partial D}}$
is the required subsolution. Conversely, for such $v$ and every
$\xi\in\partial D$, the function $v+PB_{f_\xi}$ is a continuous
$\mu$-peak at $\xi$. Thus, on a $B$-regular domain, a single continuous
$\mu$-peak already provides a continuous zero-boundary subsolution.
Whether such a subsolution always implies $B_\mu$-regularity is the
continuous-subsolution problem \cite{KolodziejNguyen,KolodziejNguyen23};
the bounded subsolution theorem alone does not yield interior
continuity. The implication holds in dimension one by
Corollary~\ref{cor:onedimensional}, and in higher dimensions, for
instance, under the Dini hypothesis of Theorem~\ref{thm:Dini} or the
orbit assumptions of Theorem~\ref{prop:orbitreg}; Example~\ref{ex:loglog}
shows that the latter are not covered by the former.
Proposition~\ref{prop:counterexample} concerns weak $\mu$-peaks and
does not settle this problem.
\end{remark}

In dimension one the linearity of $\ddc$ makes it possible to recover
continuity directly from a continuous subsolution.

\begin{corollary}\label{cor:onedimensional}
Let $n=1$. Then $(D,\mu)$ is $B_\mu$-regular if and only if $D$ is
$B$-regular and there exists $v\in\operatorname{SH}(D)\cap C(\bar D)$
with zero boundary values and $\ddc v\geq\mu$.
\end{corollary}
\begin{proof}
Necessity follows from the zero-boundary solution. For sufficiency put
$\nu:=\ddc v$. Since $\mu\leq\nu$ and $\nu-\mu\leq\nu$, the function
$v$ is a bounded subsolution for both $\mu$ and $\nu-\mu$, and
Theorem~\ref{thm:continuousfour} provides bounded subharmonic functions
$\varphi,\psi$ with zero boundary values such that
\[
 \ddc\varphi=\mu,\qquad \ddc\psi=\nu-\mu.
\]
Then $\varphi+\psi-v$ is a bounded harmonic function with zero boundary
values, so $\varphi+\psi=v$ by the maximum principle. Since $\varphi$
and $\psi$ are upper semicontinuous and $v$ is continuous, the
functions $\varphi=v-\psi$ and $\psi=v-\varphi$ are also lower
semicontinuous. Hence both are continuous in $D$ and, by their boundary
limits, on $\bar D$. Finally, $\varphi+PB_f$ is the required continuous
solution for every $f\in C(\partial D)$.
\end{proof}

In higher dimensions we recall the sufficient condition of Ko\l odziej
and Nguyen \cite[Theorem~1.1]{KolodziejNguyen}. For a function $v$ on
$\bar D$ denote its modulus of continuity by
\[
 \omega_v(t):=\sup\{|v(z)-v(w)|:z,w\in\bar D,\ |z-w|\leq t\}.
\]

\begin{theorem}\label{thm:Dini}
Let $D\Subset\C^n$ be a smoothly bounded strictly pseudoconvex domain.
Suppose that $v\in\PSH(D)\cap C(\bar D)$ vanishes on $\partial D$,
satisfies $(\ddc v)^n\geq\mu$, and
\[
 \int_0^{1/2}\frac{\omega_v(t)^{1/n}}{t|\log t|}\,dt<\infty.
\]
Then $(D,\mu)$ is $B_\mu$-regular.
\end{theorem}

The Dini condition is not necessary for $B_\mu$-regularity.
Example~\ref{ex:loglog} below exhibits finite measures on the ball, both
absolutely continuous and singular, which are covered by
Theorem~\ref{prop:orbitreg} although no continuous subsolution satisfies
the Dini condition of Theorem~\ref{thm:Dini}.

\section{Holomorphic symmetries and interior continuity}
Let $g$ be a biholomorphism of $D$ and let $\mu$ be a positive Radon
measure on $D$. Denote by $g^*\mu:=(g^{-1})_*\mu$ the pull-back of $\mu$,
that is, $g^*\mu(E)=\mu(g(E))$ for Borel sets $E\subset D$. Then
$(gh)^*=h^*g^*$, and the invariance of the Monge--Amp\`ere operator
under biholomorphisms reads
\[
 (\ddc(u\circ g))^n=g^*\bigl((\ddc u)^n\bigr)
\]

for locally bounded $u\in\PSH(D)$. We now use the comparison estimate
of Section~2 to obtain interior continuity. Only one direction of the
measure inequality has to be imposed, since the other one follows by
applying it to the inverse automorphism.

\begin{theorem}\label{prop:orbitreg}
Let $D\Subset\C^n$ be a bounded domain and let $\mu$ be a positive
Radon measure on $D$. Assume the following conditions.
\begin{enumerate}[label={\rm(\roman*)}]
\item $D$ is $B$-regular and $\mu$ admits a bounded plurisubharmonic
zero-boundary subsolution.
\item A compact group $G$ acts continuously on $\bar D$ by
biholomorphisms of $D$, and every bounded $G$-invariant
plurisubharmonic function on $D$ is continuous in $D$.
\item For each $g$ in a neighbourhood of the identity $e$ there exists
$w_g\in\PSH(D)\cap L^\infty(D)$ with zero boundary values such that
\begin{equation}\label{eq:onesided}
 \mu\leq g^*\mu+(\ddc w_g)^n,
 \qquad \|w_g\|_\infty\longrightarrow0\quad(g\to e).
\end{equation}
\end{enumerate}
Then $(D,\mu)$ is $B_\mu$-regular.
\end{theorem}
\begin{proof}
Fix $f\in C(\partial D)$ and put $u:=u_{f,\mu}$, the bounded solution
provided by Theorem~\ref{thm:continuousfour}. By the remark following
that theorem, it suffices to prove that $u$ is continuous in $D$.

We first show that $u$ varies uniformly little along the orbits of
elements close to $e$. Each $g\in G$ extends to a homeomorphism of
$\bar D$ mapping $\partial D$ onto $\partial D$. Hence $u\circ g$ is the
bounded solution with measure $g^*\mu$ and boundary values $f\circ g$,
and $v\circ g$ is a bounded zero-boundary subsolution for $g^*\mu$
whenever $v$ is one for $\mu$. Let $V_0$ be a symmetric neighbourhood
of $e$ on which \eqref{eq:onesided} holds. For $g\in V_0$, applying
\eqref{eq:onesided} to $g^{-1}$ and pulling back by $g$, we obtain
\[
 g^*\mu\leq\mu+(\ddc(w_{g^{-1}}\circ g))^n.
\]
Lemma~\ref{lem:errorcomparison}, applied with $\nu=g^*\mu$,
$w_1=w_g$ and $w_2=w_{g^{-1}}\circ g$, yields
\[
 \|u\circ g-u\|_{L^\infty(D)}\leq\|f\circ g-f\|_{C(\partial D)}
 +\max\{\|w_g\|_\infty,\|w_{g^{-1}}\|_\infty\}
 \qquad(g\in V_0).
\]
Since the action is continuous on the compact set $G\times\partial D$,
we have $f\circ g\to f$ uniformly as $g\to e$. Consequently,
\begin{equation}\label{eq:orbitvanishing}
 \sup_{z\in D}|u(gz)-u(z)|\longrightarrow0\qquad(g\to e).
\end{equation}

Next we average over the group. Let $m_G$ be the normalized Haar
measure on $G$ and define
\[
 \Phi(z):=\int_G u(gz)\,dm_G(g),\qquad z\in D.
\]
For fixed $z$ the function $g\mapsto u(gz)$ is upper semicontinuous,
hence Borel, and bounded. We claim that $\Phi$ is
plurisubharmonic. Let $z_j\to z$ in $D$. For every $g\in G$, continuity
of the action and upper semicontinuity of $u$ give
$\limsup_j u(gz_j)\leq u(gz)$. Since $u$ is bounded, the reverse Fatou
lemma on the probability space $(G,m_G)$ yields
\[
 \limsup_{j\to\infty}\Phi(z_j)
 \leq\int_G\limsup_{j\to\infty}u(gz_j)\,dm_G(g)
 \leq\Phi(z),
\]
so $\Phi$ is upper semicontinuous. Now fix $z_0\in D$ and
$a\in\C^n$ such that $z_0+\zeta a\in D$ for $|\zeta|\leq s$. For every
$g\in G$ the function $\zeta\mapsto u(g(z_0+\zeta a))$ is subharmonic,
since $g$ is holomorphic, and therefore
\[
 u(gz_0)\leq\frac1{2\pi}\int_0^{2\pi}u\bigl(g(z_0+se^{it}a)\bigr)\,dt.
\]
The integrand is upper semicontinuous, hence Borel, in $(g,t)$ and
bounded. Integrating in $g$ and using Fubini's theorem, we obtain
\[
 \Phi(z_0)\leq\frac1{2\pi}\int_0^{2\pi}
 \Phi(z_0+se^{it}a)\,dt.
\]
Thus $\Phi$ satisfies the submean inequality on every complex
line and is upper semicontinuous, which proves the claim. By the right
invariance of Haar measure, $\Phi(hz)=\Phi(z)$ for all
$h\in G$. As $\Phi$ is bounded and $G$-invariant, hypothesis
(ii) shows that $\Phi$ is continuous in $D$.

Finally, we show that $u$ is lower semicontinuous. Otherwise there are
$z_j\to z\in D$ and $\varepsilon>0$ with $u(z_j)\leq u(z)-\varepsilon$
for all $j$. By \eqref{eq:orbitvanishing}, choose an open neighbourhood
$V$ of $e$ such that $\|u\circ g-u\|_\infty<\varepsilon/4$ for $g\in V$.
Then
\[
 u(gz_j)\leq u(z_j)+\frac\varepsilon4\leq u(z)-\frac{3\varepsilon}4
 \leq u(gz)-\frac\varepsilon2\qquad(g\in V).
\]
For $g\notin V$ we still have $\limsup_j u(gz_j)\leq u(gz)$. The reverse
Fatou lemma therefore gives
\[
 \limsup_{j\to\infty}\Phi(z_j)
 \leq\int_G\limsup_{j\to\infty}u(gz_j)\,dm_G(g)
 \leq\Phi(z)-\frac\varepsilon2\,m_G(V)<\Phi(z),
\]
because Haar measure is positive on nonempty open sets. This contradicts
the continuity of $\Phi$. Hence $u$ is continuous in $D$.
\end{proof}

Condition \eqref{eq:onesided} holds with $w_g=0$ when $\mu$ is
$G$-invariant. Hence, under (ii), the three conditions of
Theorem~\ref{thm:continuousfour} are equivalent for $G$-invariant
measures. To compare Theorem~\ref{prop:orbitreg} with the Dini criterion
we use a lower bound for the modulus of continuity of subsolutions. Let
$v\in\PSH(\BB^n)\cap C(\overline{\BB^n})$ be radial, $\lambda:=(\ddc v)^n$,
and let $w\in\PSH(\BB^n)\cap C(\overline{\BB^n})$ satisfy
$(\ddc w)^n\geq c\lambda$ for a constant $c>0$. For $0<r<1$ put
$\widehat w(r):=\max_{|z|=r}w$. Comparing $w$ on $B(0,r)$ with
$\widehat w(r)+c^{1/n}(v-v(r))$ and evaluating at the origin, we obtain
\begin{equation}\label{eq:moduluslower}
 \omega_w(r)\geq\widehat w(r)-w(0)\geq c^{1/n}\bigl(v(r)-v(0)\bigr)
 \qquad(0<r<1).
\end{equation}

\begin{example}\label{ex:loglog}
Let $v\in\PSH(\BB^n)\cap C(\overline{\BB^n})$ be radial with zero
boundary values, $\lambda:=(\ddc v)^n$, and
$\mu:=(1+\varepsilon\operatorname{Re}z_1)\lambda$ with $0<\varepsilon<1$.
Theorem~\ref{prop:orbitreg} applies with $G=U(n)$: the function
$(1+\varepsilon)^{1/n}v$ is a subsolution, bounded $U(n)$-invariant
plurisubharmonic functions are continuous by
Lemma~\ref{lem:toriccontinuity} below, and since $|(gz)_1-z_1|\leq\|g-I\|$,
\[
 \mu\leq g^*\mu+(\ddc w_g)^n,\qquad
 w_g:=(\varepsilon\|g-I\|)^{1/n}v.
\]
Hence $(\BB^n,\mu)$ is $B_\mu$-regular. On the other hand, by
\eqref{eq:moduluslower} with $c=1-\varepsilon$, no continuous
subsolution for $\mu$ satisfies the Dini condition of
Theorem~\ref{thm:Dini}, and none is H\"older continuous
\cite{NguyenHolder}, as soon as
\begin{equation}\label{eq:Dinifails}
 \int_0^{1/2}\frac{(v(r)-v(0))^{1/n}}{r|\log r|}\,dr=\infty.
\end{equation}

(a) \emph{An absolutely continuous measure.} Let
\[
 v(z):=\frac{1}{\log\bigl(e+\log\frac1{|z|}\bigr)}-1,\qquad v(0):=-1.
\]
Its profile $h(t)=\frac1{\log(e-t)}-1$ in $t=\log|z|$ satisfies
\[
 h'(t)=\frac{1}{(e-t)\log^2(e-t)}>0,\qquad
 h''(t)=\frac{2+\log(e-t)}{(e-t)^2\log^3(e-t)}>0,
\]
so $v$ is plurisubharmonic, smooth outside the origin, and $\lambda$ is
finite and absolutely continuous. With $r=e^{-s}$, \eqref{eq:Dinifails}
becomes
\[
 \int_{\log2}^\infty\frac{ds}{s\log^{1/n}(e+s)}=\infty.
\]

(b) \emph{A singular measure.} Let $T_0:=0$, $T_j:=e^{j^2}$ and
\[
 a_j:=\frac{1}{j^2(T_j-T_{j-1})},\qquad
 \psi:=a_j\ \text{on }[T_{j-1},T_j),\qquad
 v(z):=-\int_0^{\log(1/|z|)}\psi(s)\,ds .
\]
Since $(a_j)$ decreases and $\int_0^\infty\psi=\sum_jj^{-2}$, the profile
of $v$ is convex, increasing and bounded. By
Lemma~\ref{lem:radialidentity} below, $\lambda$ is the sum of the
normalized invariant measures on the spheres $\{|z|=e^{-T_j}\}$ with
coefficients $a_j^n-a_{j+1}^n$, so it is finite and singular. For
$T_{j-1}\leq s<T_j$ we have
\[
 v(e^{-s})-v(0)\geq\sum_{k>j}k^{-2}\geq\frac1{j+1},
\]
and therefore
\[
 \int_0^{1/2}\frac{(v(r)-v(0))^{1/n}}{r|\log r|}\,dr
 \geq\sum_{j\geq2}\frac{2j-1}{(j+1)^{1/n}}=\infty.
\]
This measure also violates the admissible capacity bounds of
\cite{KolodziejNguyen}. Indeed, let $s_j:=T_j-1$ and
$K_j:=\overline{B(0,e^{-s_j})}$. Then $\Cap_{\BB^n}(K_j)=s_j^{-n}$ and
$\mu(K_j)\geq(1-\varepsilon)a_j^n$. If an increasing function $h>0$ with
$\int_1^\infty t^{-1}h(t)^{-1/n}\,dt<\infty$ satisfied
\[
 \mu(K)\leq C\,\frac{\Cap_{\BB^n}(K)}{h\bigl(\Cap_{\BB^n}(K)^{-1/n}\bigr)}
\]
for compact sets of small capacity near the origin, then $h(s_j)\leq C'j^{2n}$,
because $s_ja_j\geq j^{-2}$, and
\[
 \int_{s_2}^\infty\frac{dt}{t\,h(t)^{1/n}}
 \geq C''\sum_{j\geq2}\frac{\log(s_{j+1}/s_j)}{(j+1)^2}=\infty,
\]
a contradiction.
\end{example}

Before turning to more
general non-invariant measures, we verify the regularity hypothesis (ii)
of Theorem~\ref{prop:orbitreg} for the torus action on Reinhardt
domains; compare \cite[Lemma~4.11]{GeattiIannuzzi}. Here
$\mathbb T^n$ acts on $\C^n$ by
\[
 (e^{i\theta_1},\dots,e^{i\theta_n})\cdot z =(e^{i\theta_1}z_1,\dots,e^{i\theta_n}z_n).
\]

\begin{lemma}\label{lem:toriccontinuity}
Let $D\subset\C^n$ be a Reinhardt domain. Then every locally bounded
$\mathbb T^n$-invariant plurisubharmonic function on $D$ is continuous.
\end{lemma}
\begin{proof}
Let $u$ be such a function and $p\in D$. Since $u$ is upper
semicontinuous, it suffices to show that $\liminf_{z\to p}u(z)\geq u(p)$.

Assume first that all coordinates of $p$ are nonzero, and use the
local holomorphic coordinates $w=(\log z_1,\dots,\log z_n)$ near $p$. By
$\mathbb T^n$-invariance, $u=\ell(\operatorname{Re}w)$ for a function
$\ell$ defined near $\operatorname{Re}w(p)$. Such a plurisubharmonic
function is convex in $\operatorname{Re}w$: its convolutions with
radial mollifiers are again
independent of $\operatorname{Im}w$, their complex Hessian is a quarter
of their real Hessian in $\operatorname{Re}w$, and they decrease to it.
Being finite and convex, $\ell$ is continuous, so $u$ is continuous
near $p$.

In general, let $J:=\{k:p_k=0\}$, write $z=(z',z'')$ with $z'$ the
coordinates indexed by $J$, and choose $r>0$ so small that $D$ contains
the set $A$ of points with $|z_k|<r$ for $k\in J$ and
$\bigl||z_k|-|p_k|\bigr|<r$ for $k\notin J$; this is the union of the
rotations of a small polydisc centred at $p$. In each variable $z_k$
with $k\in J$, the function $u$ is radial and subharmonic on
$\{|z_k|<r\}$, hence increasing in $|z_k|$. Therefore
$u(0',z'')\leq u(z)$ on $A$. If $J\neq\{1,\dots,n\}$, the first case,
applied to the torus-invariant function $z''\mapsto u(0',z'')$, shows
that it is continuous at $p''$; hence
$\liminf_{z\to p}u(z)\geq u(0',p'')=u(p)$, and the same inequality is
immediate if $J=\{1,\dots,n\}$.
\end{proof}

In particular, bounded radial plurisubharmonic functions on the ball
are continuous. An invariant reference measure provides a convenient way
of verifying the orbit condition \eqref{eq:onesided}: its weight may vary
along the orbits, provided the variation is uniformly small near the
identity.

\begin{corollary}\label{cor:orbitweights}
Let $D\Subset\C^n$ be a $B$-regular domain and let $G$ be a compact
group acting continuously on $\bar D$ by biholomorphisms of $D$ such
that every bounded $G$-invariant plurisubharmonic function on $D$ is
continuous in $D$. Let $\lambda$ be a $G$-invariant positive Radon
measure on $D$, and let $w\in\PSH(D)\cap L^\infty(D)$ have zero boundary
values and satisfy $(\ddc w)^n\geq\lambda$. Then the following assertions
hold true.
\begin{enumerate}[label={\rm(\roman*)}]
\item If $\rho\geq0$ is a bounded Borel function on $D$ such that
\begin{equation}\label{eq:weightorbit}
 \|\rho\circ g-\rho\|_{L^\infty(\lambda)}\longrightarrow0
 \qquad(g\to e),
\end{equation}
then $(D,\rho\lambda)$ is $B_{\rho\lambda}$-regular.
\item If $\rho$ and $\sigma$ are as in \textup{(i)} and
$f,h\in C(\partial D)$, then
\[
 \|u_{f,\rho\lambda}-u_{h,\sigma\lambda}\|_{C(\bar D)}
 \leq\|f-h\|_{C(\partial D)}
 +\|w\|_\infty\|\rho-\sigma\|_{L^\infty(\lambda)}^{1/n}.
\]
\end{enumerate}
\end{corollary}
\begin{proof}
Put $\mu:=\rho\lambda$ and $M:=\|\rho\|_{L^\infty(\lambda)}$. Since
$(\ddc(M^{1/n}w))^n\geq M\lambda\geq\mu$, condition (i) of
Theorem~\ref{prop:orbitreg} holds. By the invariance of $\lambda$,
$g^*\mu=(\rho\circ g)\lambda$. With
\[
 \varepsilon(g):=\|\rho\circ g-\rho\|_{L^\infty(\lambda)}^{1/n}
\]
we thus
have
\[
 \mu\leq g^*\mu+\varepsilon(g)^n\lambda\leq g^*\mu+(\ddc(\varepsilon(g)w))^n,
 \qquad\varepsilon(g)\to0,
\]
and Theorem~\ref{prop:orbitreg} proves (i). For (ii), set
$t:=\|\rho-\sigma\|_{L^\infty(\lambda)}^{1/n}$. Then
\[
 \rho\lambda\leq\sigma\lambda+(\ddc(tw))^n,\qquad
 \sigma\lambda\leq\rho\lambda+(\ddc(tw))^n,
\]
and Lemma~\ref{lem:errorcomparison} with $w_1=w_2=tw$ yields the
estimate; the norm may be taken on $\bar D$ because both solutions are
continuous there by (i).
\end{proof}

The exponent $1/n$ in (ii) cannot be improved in general. For
$D=\BB^n$, $G=U(n)$, $\lambda=\omega_0^n$, $w=|z|^2-1$, $f=h=0$,
$\rho=t^n$ and $\sigma=0$, we have $u_{0,\rho\lambda}=tw$ and
$u_{0,\sigma\lambda}=0$, so equality holds.

\section{Stability under uniform barriers}
We use the relative capacity of Bedford and Taylor \cite{BedfordTaylor82}.
For a Borel set $E\subset D$ let
\[
 \Cap_D(E):=\sup\Bigl\{\int_E(\ddc\varphi)^n:
 \varphi\in\PSH(D),\ -1\leq\varphi\leq0\Bigr\}.
\]
If $D\subset B(0,R)$, testing with $\varphi=|z|^2/R^2-1$ shows that
$\operatorname{Vol}(E)\leq C_D\Cap_D(E)$. The first result is a
consequence of Xing's stability theorem. Unlike the finite-mass
stability theorem of Cegrell and Ko\l odziej \cite{CegrellKolodziej},
the result of Xing \cite[Corollary~2.12]{Xing08} allows an arbitrary
majorant that vanishes on pluripolar sets.

\begin{theorem}\label{thm:stability}
Let $D\Subset\C^n$ be a $B$-regular domain and let
$\mu_j\rightharpoonup\mu$ weakly on $D$, that is, against functions in
$C_c(D)$. Assume that there is $v\in\PSH(D)\cap L^\infty(D)$ with zero
boundary values such that $\mu_j\leq\nu:=(\ddc v)^n$ for all $j$. If
$f_j,f\in C(\partial D)$ and $f_j\to f$ uniformly, then the bounded
solutions $u_j:=u_{f_j,\mu_j}$ and $u:=u_{f,\mu}$ exist, and for every
$\delta>0$,
\[
 \Cap_D(\{|u_j-u|>\delta\})\longrightarrow0,\qquad
 \|u_j-u\|_{L^1(D)}\longrightarrow0.
\]
\end{theorem}
\begin{proof}
For $0\leq\chi\in C_c(D)$ we have
\[
 \int\chi\,d\mu=\lim_j\int\chi\,d\mu_j\leq\int\chi\,d\nu,
\]
so
$\mu\leq\nu$, and all solutions exist by
Theorem~\ref{thm:continuousfour}. By the comparison principle,
\[
 \|u_{f_j,\mu_j}-u_{f,\mu_j}\|_\infty\leq\|f_j-f\|_\infty;
\]
hence we may
assume $f_j=f$. Put $h:=PB_f$. By \eqref{eq:mainbarriers},
\[
 v+h\leq u_j,\ u\leq h.
\]
In particular $|u_j-u_k|\leq-v$ for all $j,k$, so
$\limsup_{z\to\partial D}|u_j-u_k|=0$ uniformly in $j$ and $k$. The
sequence $(u_j)$ is uniformly bounded, $(\ddc u_j)^n=\mu_j\to\mu$
weakly, and $\nu$ vanishes on pluripolar sets, being the
Monge--Amp\`ere measure of a bounded plurisubharmonic function. By
\cite[Corollary~2.12]{Xing08} there is $w\in\PSH(D)\cap L^\infty_{\rm loc}(D)$
with $(\ddc w)^n=\mu$ such that $u_j\to w$ in capacity on $D$.
Convergence in capacity implies local convergence in Lebesgue measure,
so along a subsequence $v+h\leq w\leq h$ almost everywhere. Since a
plurisubharmonic function is the limit of its averages over small
balls, these inequalities hold everywhere in $D$. Thus $w$ is bounded,
has boundary limits $f$, and $w=u$ by uniqueness. Finally, for
$\delta>0$,
\[
 \|u_j-u\|_{L^1(D)}\leq\delta\operatorname{Vol}(D)
 +\|v\|_\infty C_D\Cap_D(\{|u_j-u|>\delta\}),
\]
which proves the convergence in $L^1(D)$.
\end{proof}

No finiteness or absolute continuity assumption on $\nu$ is required in
Theorem~\ref{thm:stability}.

\begin{remark}
Even on the unit ball, pointwise convergence of continuous boundary data
need not imply pointwise convergence of their Perron--Bremermann
envelopes \cite{DieuIJM07}.
\end{remark}

A common barrier also controls the error when a measure is truncated
near the boundary. The following estimate adapts the truncation
argument in the proof of \cite[Theorem~1.1]{KolodziejNguyen}, without
any continuity assumption on the subsolution.

\begin{proposition}\label{prop:uniformtails}
Let $D\Subset\C^n$ be a $B$-regular domain, and let
$v\in\PSH(D)\cap L^\infty(D)$ have zero boundary values. Let
$0\leq\mu\leq(\ddc v)^n$, let $K\subset D$ be compact, and put
$\mu_K:=\mathbf 1_K\mu$ and $\epsilon_K:=\sup_{D\setminus K}(-v)$. Then,
for every $f\in C(\partial D)$,
\[
 0\leq u_{f,\mu_K}-u_{f,\mu}\leq\epsilon_K\quad\text{in }D.
\]
\end{proposition}
\begin{proof}
Both solutions exist since $v$ is a subsolution for $\mu$ and $\mu_K$.
Let $\epsilon>\epsilon_K$ and put $v_\epsilon:=\max\{v,-\epsilon\}$. On
the open set $D\setminus K$ we have $v_\epsilon=v$, so locality yields
$(\ddc v_\epsilon)^n\geq\mathbf 1_{D\setminus K}\mu$. The function
$v_\epsilon$ has zero boundary values and $-\epsilon\leq v_\epsilon\leq0$.
Hence
\[
 (\ddc(u_{f,\mu_K}+v_\epsilon))^n\geq\mu_K+\mathbf 1_{D\setminus K}\mu=\mu,
\]
and the comparison principle yields
\[
 u_{f,\mu_K}+v_\epsilon\leq u_{f,\mu}\leq u_{f,\mu_K}.
\]
Letting
$\epsilon\downarrow\epsilon_K$ proves the estimate.
\end{proof}

If $(K_m)$ is an exhaustion of $D$ by compact sets with
$K_m\subset\operatorname{int}K_{m+1}$, then $\epsilon_{K_m}\to0$ by the
zero boundary values of $v$, so $u_{f,\mathbf 1_{K_m}\mu}\to u_{f,\mu}$
uniformly, and the convergence is uniform in $f$ and in
$\mu\leq(\ddc v)^n$.

As an application, continuous densities lead to continuous solutions,
without any growth condition near the boundary beyond the existence of
a bounded subsolution.

\begin{proposition}\label{prop:continuousdensity}
Let $D\Subset\C^n$ be a $B$-regular domain, and let $\mu=g\,\vol$ with
$0\leq g\in C(D)$. If $\mu$ admits a bounded zero-boundary subsolution,
then $(D,\mu)$ is $B_\mu$-regular.
\end{proposition}
\begin{proof}
Let $v$ be a bounded zero-boundary subsolution, let $(K_m)$ be an
exhaustion of $D$ as above, and fix $f\in C(\partial D)$. Choose
$0\leq\chi_m\leq1$ in $C_c(D)$ equal to $1$ on $K_m$, and put
$\mu_m=\chi_m\mu$. Since $\mathbf 1_{K_m}\mu\leq\mu_m\leq\mu$,
comparison and Proposition~\ref{prop:uniformtails} yield
\[
 0\leq u_{f,\mu_m}-u_{f,\mu}\leq\epsilon_{K_m}\longrightarrow0.
\]
It remains to show that $u:=u_{f,\mu_m}$ is continuous. Extend the density
$Q=\chi_m g$ by zero outside $D$. On $D_h=D\cap(D-h)$ the densities
of $u(\cdot+h)$ and $u$ differ by at most the modulus of continuity
$\omega_Q(|h|)$. Their boundary discrepancy tends uniformly to zero:
at each point of $\partial D_h$ one of the two arguments lies on
$\partial D$, and $u$ has the continuous boundary limits $f$.
More explicitly, for any continuous extension $F$ of $f$ to $\bar D$,
$u-F$ tends uniformly to zero in boundary collars. It follows that
\[
 \limsup_{z\to\partial D_h}|u(z+h)-u(z)|\leq\eta(h)
 \quad\text{with }\eta(h)\to0 .
\]
Choose $R$ with $D\subset B(0,R)$ and $c_n>0$ such that
$\omega_0^n=c_n\vol$. Adding
\[
 \Bigl(\frac{\omega_Q(|h|)}{c_n}\Bigr)^{1/n}(|z|^2-R^2)-\eta(h)
\]
to either function and applying comparison on $D_h$ yields
\[
 \sup_{D_h}|u(z+h)-u(z)|
 \leq \eta(h)+R^2(\omega_Q(|h|)/c_n)^{1/n}.
\]
Consequently $u\in C(\bar D)$, and the uniform convergence
$u_{f,\mu_m}\to u_{f,\mu}$ proves the assertion.
\end{proof}

The translation argument goes back to Bedford and Taylor
\cite{BedfordTaylor}; the point of Proposition~\ref{prop:continuousdensity}
is that $g$ may be unbounded near $\partial D$.

In symmetric situations, the orbit estimate of Section~3 strengthens
convergence in capacity to uniform convergence. In contrast to
Corollary~\ref{cor:orbitweights}, the weights need not converge in
$L^\infty$. Let $G$ be a compact group acting continuously on $\bar D$
by biholomorphisms of $D$ such that bounded $G$-invariant
plurisubharmonic functions on $D$ are continuous. Denote by $\Omega_G$
the set of points of $D$ having a neighbourhood on which every uniformly
bounded family of $G$-invariant plurisubharmonic functions on $D$ is
equicontinuous; it is open and $G$-invariant. Denote by $E_G$ the set of
points $p\in D\setminus\Omega_G$ which do not admit arbitrarily small
open neighbourhoods $W\Subset D$ with $\partial W\subset\Omega_G$.

\begin{theorem}\label{thm:uniformorbitstability}
Let $D\Subset\C^n$ be a $B$-regular domain and let $G$ be as above. Let
$\nu$ be a $G$-invariant positive Radon measure on $D$ admitting a
bounded zero-boundary subsolution, let $M>0$, and let $\rho_j$ be Borel
functions with $0\leq\rho_j\leq M$ $\nu$-almost everywhere. Assume the
following conditions.
\begin{enumerate}[label={\rm(\alph*)}]
\item $\rho_j\nu\rightharpoonup\mu$ weakly on $D$.
\item The function
\[
 \varphi(g):=\sup_j\|\rho_j\circ g-\rho_j\|_{L^\infty(\nu)}\qquad(g\in G)
\]
satisfies $\varphi(g)\to0$ as $g\to e$.
\item $f_j,f\in C(\partial D)$ and $f_j\to f$ uniformly.
\end{enumerate}
Then the following assertions hold true.
\begin{enumerate}[label={\rm(\roman*)}]
\item $(D,\rho_j\nu)$ is $B_{\rho_j\nu}$-regular for every $j$, and
$(D,\mu)$ is $B_\mu$-regular.
\item $u_{f_j,\rho_j\nu}\to u_{f,\mu}$ uniformly on $\bar D\setminus U$
for every open set $U\supset E_G$.
\item If $\nu$ vanishes on an open set $U\supset E_G$, then
$u_{f_j,\rho_j\nu}\to u_{f,\mu}$ uniformly on $\bar D$.
\end{enumerate}
\end{theorem}
\begin{proof}
Replacing $\nu$ by $M\nu$ and $\rho_j$ by $\rho_j/M$, we may assume
$M=1$. Let $v:=u_{0,\nu}$. Since $v\circ g$ solves the same problem for
$g\in G$, uniqueness shows that $v$ is $G$-invariant, and the invariant
case of Theorem~\ref{prop:orbitreg} shows that $v\in C(\bar D)$. As in
the proof of Theorem~\ref{thm:stability}, $\mu\leq\nu$, so
$\mu=\rho\nu$ with $0\leq\rho\leq1$. By invariance,
$g^*(\rho_j\nu)=(\rho_j\circ g)\nu$, hence
\[
 \rho_j\nu\leq g^*(\rho_j\nu)+\varphi(g)\nu,\qquad
 g^*(\rho_j\nu)\leq\rho_j\nu+\varphi(g)\nu .
\]
These inequalities pass to the weak limit and give
$\|\rho\circ g-\rho\|_{L^\infty(\nu)}\leq\varphi(g)$, so
Corollary~\ref{cor:orbitweights}, with $\lambda=\nu$ and $w=v$, proves
(i). By comparison we may assume $f_j=f$; denote the solutions by $u_j$
and $u$. By Theorem~\ref{thm:stability}, $u_j\to u$ in $L^1(D)$, and
$|u_j-u|\leq-v$ by \eqref{eq:mainbarriers}. Since
$\varphi(g)\nu=(\ddc(\varphi(g)^{1/n}v))^n$, Lemma~\ref{lem:errorcomparison}
yields the common orbit estimate
\[
 \sup_j\|u_j\circ g-u_j\|_\infty
 \leq\|f\circ g-f\|_\infty+\varphi(g)^{1/n}\|v\|_\infty
 \qquad(g\in G),
\]
and the same estimate holds for $u$.

\emph{Step 1: uniform convergence on compact subsets of $\Omega_G$.}
Let $m_G$ be the normalized Haar measure on $G$, and put
\[
 \Phi_j(z):=\int_Gu_j(gz)\,dm_G(g),\qquad
 \Phi(z):=\int_Gu(gz)\,dm_G(g)\qquad(z\in D).
\]
As in the proof of Theorem~\ref{prop:orbitreg}, these are
$G$-invariant plurisubharmonic functions, bounded uniformly in $j$. Let
$K\subset D$ be compact. The set $G\cdot K$ is compact, and since $G$ is
compact, the Jacobians of the maps $g^{-1}$, $g\in G$, are bounded on
$G\cdot K$ by a constant $C_K$, by the Cauchy estimates. Changing
variables and using Fubini's theorem, we get
\[
 \int_K|\Phi_j-\Phi|\,dV\leq C_K\int_{G\cdot K}|u_j-u|\,dV\longrightarrow0 .
\]
Together with the equicontinuity of $(\Phi_j)$ on compact subsets of
$\Omega_G$, this implies that $\Phi_j\to\Phi$ locally uniformly on
$\Omega_G$. Let $L\subset\Omega_G$ be compact and $G$-invariant. Since
$u$ is continuous, the Hartogs lemma yields $\sup_L(u_j-u)\leq o(1)$.
If $u_j\to u$ were not uniform on $L$, then, after passing to a
subsequence, there would be $z_j\in L$ and $\varepsilon>0$ with
$u_j(z_j)\leq u(z_j)-\varepsilon$. By the common orbit estimate, choose
an open neighbourhood $V\subset G$ of $e$ on which its right-hand side
is smaller than $\varepsilon/4$. Then $u_j(gz_j)-u(gz_j)\leq-\varepsilon/2$
for $g\in V$, while $u_j(gz_j)-u(gz_j)\leq o(1)$ for all $g$, because
$L$ is $G$-invariant. Integration over $G$ yields
\[
 \Phi_j(z_j)-\Phi(z_j)\leq-\frac\varepsilon2\,m_G(V)+o(1),
\]
contradicting the uniform convergence of the averages on $L$. Since
every compact subset $K$ of $\Omega_G$ lies in the compact $G$-invariant
set $G\cdot K\subset\Omega_G$, we conclude that $u_j\to u$ uniformly on
compact subsets of $\Omega_G$.

\emph{Step 2: a local barrier.} Let $W\Subset D$ be open and put
$w:=v-\sup_Wv$. Then $w\leq0$, $(\ddc w)^n=\nu$, and since
$\rho,\rho_j\leq1$,
\[
 (\ddc(u+w))^n\geq\rho\nu+\nu\geq(\ddc u_j)^n,
 \qquad
 (\ddc(u_j+w))^n\geq\rho_j\nu+\nu\geq(\ddc u)^n
\]
on $W$. Comparison on $W$ yields
\[
 \sup_W|u_j-u|\leq\sup_{\partial W}|u_j-u|+\operatorname*{osc}_Wv .
\]

\emph{Step 3: proof of (ii).} Let $U\supset E_G$ be open and
$\epsilon>0$. Since $v\in C(\bar D)$ vanishes on $\partial D$, there is
a compact set $K\subset D$ with $|u_j-u|\leq-v<\epsilon$ on
$D\setminus K$. Every point $p$ of the compact set $K\setminus U$ has
an open neighbourhood $N_p$ with
\[
 \limsup_j\sup_{N_p}|u_j-u|\leq\epsilon .
\]
If $p\in\Omega_G$, this follows from Step~1 with $N_p\Subset\Omega_G$.
Otherwise $p\notin E_G$, and we take $N_p=W$ with
$\partial W\subset\Omega_G$ and $\operatorname{osc}_Wv<\epsilon$, which
is possible by the continuity of $v$, and apply Steps~1 and~2. Covering
$K\setminus U$ by finitely many $N_p$ and using that all solutions have
the boundary values $f$, we obtain (ii).

\emph{Step 4: proof of (iii).} Let $\epsilon>0$, choose $t>0$ such that
$|u_j-u|<\epsilon$ on $\{z\in D:\operatorname{dist}(z,\partial D)\leq t\}$,
and put $W:=\{z\in U:\operatorname{dist}(z,\partial D)>t\}$. Then
$\bar W\subset D$, both $u_j$ and $u$ are maximal on $W$, and every
point of $\partial W$ lies either in $\bar D\setminus U$ or in the
collar. Comparison on $W$ and (ii) yield
\[
 \limsup_j\sup_W|u_j-u|\leq\limsup_j\sup_{\partial W}|u_j-u|\leq\epsilon .
\]
Together with (ii) on $\bar D\setminus U$, this proves (iii).
\end{proof}

The exceptional set $E_G$ can be described in the main examples.

\begin{corollary}\label{cor:exceptional}
\begin{enumerate}[label={\rm(\roman*)}]
\item Let $D\Subset\C^n$ be a $B$-regular Reinhardt domain, let
$G\subset U(n)$ be a compact group containing $\mathbb T^n$ with
$g(D)=D$ for $g\in G$, and put $Z:=\{z:z_1\cdots z_n=0\}$. Then $G$
satisfies the hypotheses of Theorem~\ref{thm:uniformorbitstability},
and $E_G\subset D\cap Z$. Moreover, $E_G=\emptyset$ if $D\cap Z=\emptyset$
or $n=1$.
\item On the ball $\BB^n$, $E_G=\emptyset$ for $G=U(n)$ and for the
stabilizer $G_a:=\varphi_a^{-1}U(n)\varphi_a$ of a point $a\in\BB^n$,
where $\varphi_a\in\operatorname{Aut}(\BB^n)$ and $\varphi_a(a)=0$.
\end{enumerate}
\end{corollary}
\begin{proof}
(i) Bounded $G$-invariant plurisubharmonic functions are
$\mathbb T^n$-invariant, hence continuous by
Lemma~\ref{lem:toriccontinuity}. On $D\setminus Z$ they are locally
convex functions of $(\log|z_1|,\dots,\log|z_n|)$ by the first step of
the proof of that lemma, and uniformly bounded convex functions are
uniformly Lipschitz on compact subsets of their domain. Hence
$D\setminus Z\subset\Omega_G$, and $E_G\subset D\cap Z$. If $n=1$, then
$D\cap Z\subset\{0\}$, and the circles $\{|z|=r\}$ with small $r>0$ lie
in $\Omega_G$, so $0\notin E_G$.

(ii) For $G=U(n)$, the invariant functions are radial, their profiles
are convex increasing functions of $\log|z|$, and the same Lipschitz
bound shows that $\BB^n\setminus\{0\}\subset\Omega_G$; the spheres
$\{|z|=r\}$ show that $0\notin E_G$. For $G_a$, a function $u$ is
$G_a$-invariant if and only if $u\circ\varphi_a^{-1}$ is radial, so the
previous case and the uniform continuity of $\varphi_a$ on compact sets
give $\BB^n\setminus\{a\}\subset\Omega_{G_a}$, while the
pseudohyperbolic spheres $\{|\varphi_a|=r\}$ show that $a\notin E_{G_a}$.
\end{proof}

For the torus alone, the averages are only functions of
$(|z_1|,\dots,|z_n|)$, and when $n\geq2$ every neighbourhood of a point
of $D\cap Z$ with some nonzero coordinate has boundary points in the
same stratum of $Z$; this is why the barrier of Step~2 does not reach
$D\cap Z$ in general. We do not know whether $E_{\mathbb T^n}=\emptyset$
for general Reinhardt domains. Corollary~\ref{cor:exceptional}(ii)
applies, for instance, to $G=G_a$ and the measure
\[
 \nu=\bigl(\ddc\max\{\log|\varphi_a|,\log r\}\bigr)^n\qquad(0<r<1),
\]
which is carried by the pseudohyperbolic sphere $\{|\varphi_a|=r\}$:
for weights with a common modulus along $G_a$, the solutions converge
uniformly on $\overline{\BB^n}$.

\begin{remark}
Condition (b) constrains the weights only along the orbits of $G$, and
the weights need not converge in $L^\infty(\nu)$; by
Corollary~\ref{cor:exceptional}(ii) the convergence is uniform on the
closed ball when $G=U(n)$. For instance, on the
ball with $G=U(n)$, let $\nu=(1-|z|^2)^{-s}\vol$ with $1\leq s<n+1$, a
measure of infinite mass with a continuous radial zero-boundary
potential by Theorem~\ref{thm:radial}, and for $0<\varepsilon<1$ let
\[
 \rho_j(z):=\frac{1+\sin(j|z|)}{2}\cdot
 \frac{1+\varepsilon\operatorname{Re}z_1}{1+\varepsilon}.
\]
Condition (b) holds, and the Riemann--Lebesgue lemma shows that
\[
 \rho_j\nu\rightharpoonup\frac{1+\varepsilon\operatorname{Re}z_1}{2(1+\varepsilon)}\,\nu
\]
weakly, so the solutions converge uniformly on $\overline{\BB^n}$.
\end{remark}

\section{Reinhardt domains and radial measures}
Coordinatewise rotations supply a natural instance of
Theorem~\ref{prop:orbitreg}: by Lemma~\ref{lem:toriccontinuity}, the
regularity hypothesis holds for $G=\mathbb T^n$ on every Reinhardt
domain.

\begin{corollary}\label{thm:toric}
Let $D\Subset\C^n$ be a Reinhardt domain and let $\mu$ be a positive
$\mathbb T^n$-invariant Radon measure on $D$. Then the three conditions
of Theorem~\ref{thm:continuousfour} are equivalent. In particular,
$(D,\mu)$ is $B_\mu$-regular if and only if $D$ is $B$-regular and
there exists $v\in\PSH(D)\cap L^\infty(D)$ with zero boundary values and
$(\ddc v)^n\geq\mu$.
\end{corollary}
\begin{proof}
The torus acts continuously on $\bar D$ by biholomorphisms of $D$,
and hypothesis (ii) of Theorem~\ref{prop:orbitreg} holds by
Lemma~\ref{lem:toriccontinuity}. The assertion is therefore the
invariant case of Theorem~\ref{prop:orbitreg} noted after its proof.
\end{proof}

By Theorem~\ref{thm:continuousfour}, the inequality $(\ddc v)^n\geq\mu$
may equivalently be replaced by equality. The same argument covers
non-invariant weighted measures: if $\lambda$ is a torus-invariant
measure with a bounded zero-boundary subsolution on a $B$-regular
Reinhardt domain, and $\rho\geq0$ is a bounded Borel weight satisfying
\eqref{eq:weightorbit} for $G=\mathbb T^n$, then
Corollary~\ref{cor:orbitweights} shows that $\rho\lambda$ admits
continuous Dirichlet solutions and provides the corresponding
quantitative estimate. Combining the toric criterion with the geometric
characterization of $B$-regular Reinhardt domains, we obtain a
formulation in terms of hyperconvexity and the absence of analytic
discs in the boundary.

\begin{corollary}\label{cor:geometric_toric}
Let $D\Subset\C^n$ be a Reinhardt domain and let $\mu$ be a positive
$\mathbb T^n$-invariant Radon measure on $D$. Then $(D,\mu)$ is
$B_\mu$-regular if and only if the following three conditions hold.
\begin{enumerate}[label={\rm(\alph*)}]
\item $D$ is hyperconvex.
\item $\partial D$ contains no nonconstant analytic disc.
\item There exist $v\in\PSH(D)\cap L^\infty(D)$ and $g\in C(\partial D)$
such that $(\ddc v)^n\geq\mu$ and $\lim_{z\to\xi}v(z)=g(\xi)$ for all
$\xi\in\partial D$.
\end{enumerate}
\end{corollary}
\begin{proof}
By \cite[Proposition~3.1]{DieuDungHung05}, a bounded Reinhardt domain is
$B$-regular precisely when it is hyperconvex and its boundary contains
no nonconstant analytic disc. Under (a) and (b), the function
$v+PB_{-g}$ is therefore a bounded zero-boundary subsolution for $\mu$,
and Corollary~\ref{thm:toric} yields $B_\mu$-regularity. Conversely, if
$(D,\mu)$ is $B_\mu$-regular, then $D$ is $B$-regular, and $v=u_{0,\mu}$
satisfies (c).
\end{proof}

No continuity of the subsolution in $D$ is assumed in (c), and by
Theorem~\ref{thm:continuousfour} one may equivalently require zero
boundary values, or equality for a bounded zero-boundary solution.

\begin{remark}\label{rem:power_domains}
For arbitrary $a_1,\dots,a_n>0$, the Reinhardt domain
\[
 D_{\mathbf a}:=\Bigl\{z\in\C^n:\ \sum_{j=1}^n|z_j|^{a_j}<1\Bigr\}
\]
is $B$-regular by \cite[Corollary~3.4]{DieuDungHung05}, including the
case of non-smooth boundary. Hence, for every torus-invariant measure
$\mu$ on $D_{\mathbf a}$, the existence of a bounded zero-boundary
subsolution is necessary and sufficient for continuous Dirichlet
solvability with arbitrary continuous boundary values.
\end{remark}

The toric criterion also covers measures carried by totally real tori,
with weights that are not torus-invariant.

\begin{example}\label{ex:product_torus}
Fix $0<r_j<1$ with $\sum_{j=1}^nr_j^2<1$, and put
\[
 \Psi(z):=\sum_{j=1}^n\max\{\log|z_j|,\log r_j\},\qquad
 T:=\{z:|z_j|=r_j,\ j=1,\dots,n\},\qquad \nu:=(\ddc\Psi)^n.
\]
The function $\Psi$ is continuous, plurisubharmonic and torus-invariant.
Near a point with $|z_j|<r_j$ it does not depend on $z_j$, and near a
point with $|z_j|>r_j$ its $j$-th term is pluriharmonic; in both cases
$(\ddc\Psi)^n$ vanishes locally. Hence $\nu$ is carried by the real
$n$-torus $T\subset\BB^n$ and is singular with respect to Lebesgue
measure. In fact, approximating each term by smooth subharmonic
functions of one variable and using the Bedford--Taylor convergence
theorem, one finds that $\nu$ is $n!$ times the product of the
normalized arc-length measures on the circles $\{|z_j|=r_j\}$.

Let $w:=\Psi+PB_{-\Psi}$ on $\BB^n$. Since $\Psi\geq\sum_j\log r_j$ and
$PB_{-\Psi}\geq0$, we have $w\in\PSH(\BB^n)\cap C(\overline{\BB^n})$,
$w|_{\partial\BB^n}=0$, $\|w\|_\infty\leq\sum_j\log\frac1{r_j}$ and
$(\ddc w)^n\geq\nu$. By Lemma~\ref{lem:toriccontinuity},
Corollary~\ref{cor:orbitweights} applies with $G=\mathbb T^n$ and
$\lambda=\nu$. For every nonnegative $\rho\in C(T)$, uniform continuity
on the compact torus-invariant set $T$ yields \eqref{eq:weightorbit};
hence $(\BB^n,\rho\nu)$ is $B_{\rho\nu}$-regular, and assertion (ii) of
Corollary~\ref{cor:orbitweights} with $\sigma=0$ yields
\[
 PB_f-\|\rho\|_{C(T)}^{1/n}\sum_{j=1}^n\log\frac1{r_j}
 \leq u_{f,\rho\nu}\leq PB_f
 \qquad(f\in C(\partial\BB^n)).
\]
Since $T\cap Z=\emptyset$, the measure $\nu$ vanishes on the open set
$\BB^n\setminus T$, which contains $E_{\mathbb T^n}\subset Z$ by
Corollary~\ref{cor:exceptional}. Hence, for weights satisfying the
hypotheses of Theorem~\ref{thm:uniformorbitstability} with reference
measure $\nu$ and $G=\mathbb T^n$, the solutions converge uniformly on
the closed ball by assertion (iii) of that theorem.
For instance, a single non-invariant weight is
$\rho(z)=|z_1+z_2|^2$ when $n\geq2$.
\end{example}

For a radial measure $\mu$ on $\BB^n$ set
$M_\mu(r):=\mu(\{z:|z|<r\})$ for $0<r<1$. For such measures the
equation reduces to a one-dimensional convex profile. The key identity
relates the profile to the radial mass.

\begin{lemma}\label{lem:radialidentity}
Let $h\colon(-\infty,0)\to\R$ be convex, increasing and bounded, and put
$u:=h(\log|z|)$ on $\BB^n\setminus\{0\}$ and
$u(0):=\lim_{t\to-\infty}h(t)$. Then $u\in\PSH(\BB^n)\cap C(\BB^n)$ and,
denoting by $h'_-$ the left derivative of $h$,
\begin{equation}\label{eq:radialidentity}
 (\ddc u)^n(B(0,r))=\bigl(h'_-(\log r)\bigr)^n\qquad(0<r<1).
\end{equation}
\end{lemma}
\begin{proof}
The function $u$ is plurisubharmonic on $\BB^n\setminus\{0\}$, bounded,
hence plurisubharmonic on $\BB^n$, and continuous by
Lemma~\ref{lem:toriccontinuity}. Identity \eqref{eq:radialidentity} is
classical; it is a special case of Demailly's Lelong--Jensen formula
\cite{Demailly87}, see also \cite[Chapter~III]{DemaillyBook}. For the
reader's convenience we sketch the argument. If $h$ is smooth, then
$d\log|z|$ vanishes on the spheres $\{|z|=s\}$, so Stokes' theorem and
the normalization \eqref{eq:normalization} show that the shell
$\{\epsilon<|z|<r\}$ has mass $h'(\log r)^n-h'(\log\epsilon)^n$; letting
$\epsilon\to0$ yields \eqref{eq:radialidentity}, because $h'(t)\to0$ as
$t\to-\infty$ and $(\ddc u)^n$ has no atom at the origin. In general,
convolve $h$ with smooth kernels supported in $[-\frac1k,0]$; their
derivatives converge to $h'_-$ at every point, and the Bedford--Taylor
convergence theorem, together with the left continuity of both sides of
\eqref{eq:radialidentity} in $r$, yields the identity for all $r$.
\end{proof}

For a $U(n)$-invariant measure the bounded solvability condition
becomes an explicit integrability criterion.

\begin{theorem}\label{thm:radial}
Let $\mu$ be a positive $U(n)$-invariant Radon measure on $\BB^n$. Then
the following conditions are equivalent.
\begin{enumerate}[label={\rm(\roman*)}]
\item $(\BB^n,\mu)$ is $B_\mu$-regular.
\item The zero-boundary problem for $\mu$ has a solution in
$\PSH(\BB^n)\cap L^\infty(\BB^n)$.
\item The radial mass satisfies
\begin{equation}\label{eq:radialcriterion}
 \int_0^1\frac{M_\mu(r)^{1/n}}{r}\,dr<\infty.
\end{equation}
\end{enumerate}
In this case the zero-boundary solution is
\[
 v_\mu(z)=-\int_{|z|}^1\frac{M_\mu(r)^{1/n}}{r}\,dr.
\]
\end{theorem}
\begin{proof}
Since the ball is $B$-regular, (i) and (ii) are equivalent by
Corollary~\ref{thm:toric}. Assume (iii) and put
\[
 h(t):=-\int_{e^t}^1M_\mu(r)^{1/n}\,\frac{dr}r\qquad(t<0).
\] Since $M_\mu$
is increasing and left continuous, $h$ is convex, increasing and
bounded, with $h'_-(t)=M_\mu(e^t)^{1/n}$ and $h(t)\to0$ as $t\to0$. By
Lemma~\ref{lem:radialidentity}, $v_\mu=h(\log|z|)$ is plurisubharmonic
and continuous on $\overline{\BB^n}$, vanishes on the boundary, and
$(\ddc v_\mu)^n(B(0,r))=M_\mu(r)$ for all $r$. Neither measure charges
the origin: $(\ddc v_\mu)^n$ because $v_\mu$ is bounded, and $\mu$
because otherwise \eqref{eq:radialcriterion} would fail. A
$U(n)$-invariant Radon measure on $\BB^n\setminus\{0\}$ is determined by
its radial distribution, since the normalized surface measure is the
only $U(n)$-invariant probability measure on each sphere. Hence
$(\ddc v_\mu)^n=\mu$, and (ii) holds.

Conversely, let $v$ be the bounded zero-boundary solution in (ii). By
uniqueness and the invariance of $\mu$, $v$ is radial. Hence
$v=h(\log|z|)$ on $\BB^n\setminus\{0\}$, where $h$ is convex (as in the
first step of the proof of Lemma~\ref{lem:toriccontinuity}), increasing
by the maximum principle on spheres, bounded, and $h(t)\to0$ as $t\to0$.
Two plurisubharmonic functions that agree outside a point agree
everywhere, so $v$ is the function associated with $h$ in
Lemma~\ref{lem:radialidentity}. By \eqref{eq:radialidentity},
$h'_-(\log r)=M_\mu(r)^{1/n}$, and therefore
\[
 -h(\log r)=\int_r^1M_\mu(s)^{1/n}\,\frac{ds}s .
\] Boundedness of $h$
yields (iii).
\end{proof}

For every $\xi\in\partial\BB^n$ the function
$v_\mu+\operatorname{Re}\langle z,\xi\rangle-1$ is then a continuous
$\mu$-peak at $\xi$, with Monge--Amp\`ere measure equal to $\mu$. No
finiteness assumption on $\mu(\BB^n)$ is needed in
Theorem~\ref{thm:radial}, and an atom at the origin forces the integral
in \eqref{eq:radialcriterion} to diverge, as expected, since the
Monge--Amp\`ere measure of a bounded plurisubharmonic function does not
charge pluripolar sets.

\begin{remark}\label{rem:branched}
The radial criterion persists under finite branched power maps. Let
$m_1,\dots,m_n$ be positive integers, and put
\[
 F(z):=(z_1^{m_1},\dots,z_n^{m_n}),\qquad
 D_{\mathbf m}:=\Bigl\{z\in\C^n:\sum_{j=1}^n|z_j|^{2m_j}<1\Bigr\},
\]
a $B$-regular domain by Remark~\ref{rem:power_domains}. For a positive
$U(n)$-invariant Radon measure $\mu$ on $\BB^n$, let $F^*\mu$ be its
pull-back counting multiplicities, that is,
\[
 \int\chi\,d(F^*\mu)=\int_{\BB^n}\sum_{F(z)=w}\operatorname{mult}_z(F)\,
 \chi(z)\,d\mu(w)\qquad(0\leq\chi\in C_c(D_{\mathbf m})).
\]
Then $(D_{\mathbf m},F^*\mu)$ is $B_{F^*\mu}$-regular if and only if
\eqref{eq:radialcriterion} holds, and the zero-boundary solution is then
$v_\mu\circ F$. Indeed, under \eqref{eq:radialcriterion} the measure
$\mu$ charges neither the origin nor the coordinate hyperplanes, which
contain the critical values of $F$. Outside these hyperplanes $F$ is a
finite covering by local biholomorphisms, so
$(\ddc(v_\mu\circ F))^n=F^*\mu$ there, and both measures vanish on the
pluripolar set where some $z_j=0$. Since $F^*\mu$ is torus-invariant,
Corollary~\ref{thm:toric} yields $B_{F^*\mu}$-regularity. Conversely,
let $u$ be a bounded zero-boundary solution. Then $\mu(\{0\})=0$, since
otherwise $F^*\mu$ would have an atom. Comparing $u$ with
$v_{\mu_k}\circ F$ for $\mu_k:=\mathbf 1_{\{1/k\leq|w|\leq1-1/k\}}\mu$,
we get
\[
 u(0)\leq-\int_0^1\frac{M_{\mu_k}(r)^{1/n}}r\,dr ,
\]
and letting $k\to\infty$ yields \eqref{eq:radialcriterion}.
\end{remark}

The radial mass formula distinguishes singularities in the interior
from mass accumulation near the boundary. In the next two examples we
determine the corresponding solvability thresholds. Recall that
$\omega_0=\ddc|z|^2$, and denote by $\sigma_{2n-1}$ the area of the unit
sphere in $\R^{2n}$.

\begin{example}\label{ex:gamma}
For $\gamma>1$ consider the finite, absolutely continuous measures
\[
 d\nu_\gamma(z):=\frac{\mathbf 1_{\{|z|<e^{-2}\}}}
 {|z|^{2n}(\log(e/|z|))^\gamma}\,\vol.
\]
Polar coordinates and the substitution $s=\log(e/t)$ yield
\[
 M_{\nu_\gamma}(r)=\frac{\sigma_{2n-1}}{\gamma-1}
 \bigl(\log(e/r)\bigr)^{1-\gamma}\qquad(0<r<e^{-2}).
\]
Since $\int_0M_{\nu_\gamma}(r)^{1/n}\,\frac{dr}r$ is finite exactly when
$(\gamma-1)/n>1$, Theorem~\ref{thm:radial} shows that
$(\BB^n,\nu_\gamma)$ is $B_{\nu_\gamma}$-regular if and only if
$\gamma>n+1$. In this case, with
$K_\gamma:=(\sigma_{2n-1}/(\gamma-1))^{1/n}$ and $c_\gamma:=(\gamma-1)/n>1$,
integration of the radial formula from $0$ to $r$ yields
\[
 v_{\nu_\gamma}(r)-v_{\nu_\gamma}(0)
 =\frac{K_\gamma}{c_\gamma-1}\bigl(\log(e/r)\bigr)^{-(\gamma-n-1)/n}
 \qquad(0<r<e^{-2}),
\]
so the solution is continuous at the origin but not H\"older
continuous there with any positive exponent. For $\gamma=n+1$ the
radial potential diverges like $-K_{n+1}\log\log(e/|z|)$. Thus two
absolutely continuous measures of the same finite mass may behave
differently: for $\nu=\nu_{n+1}$ and $\mu=t^n\omega_0^n$, where
$t^n\int_{\BB^n}\omega_0^n=\nu(\BB^n)$, the pair $(\BB^n,\mu)$ is
$B_\mu$-regular, with solution $t(|z|^2-1)$, whereas $(\BB^n,\nu)$ is
not $B_\nu$-regular.
\end{example}

In contrast to the preceding interior singularity, a measure may have
infinite total mass solely because of its behaviour near the boundary.

\begin{example}\label{ex:boundary}
For $s>0$ let $d\lambda_s(z):=(1-|z|^2)^{-s}\vol$. Then
$M_{\lambda_s}(r)\asymp r^{2n}$ near $r=0$, while, as $r\to1$,
\[
 M_{\lambda_s}(r)\asymp
 \begin{cases}
 1,&0<s<1,\\
 \log\frac1{1-r},&s=1,\\
 (1-r)^{1-s},&s>1;
 \end{cases}
\]
more precisely,
\[
 M_{\lambda_s}(r)=\frac{\sigma_{2n-1}}{2^s(s-1)}(1-r)^{1-s}(1+o(1))
\]

for $s>1$. By Theorem~\ref{thm:radial}, $(\BB^n,\lambda_s)$ is
$B_{\lambda_s}$-regular if and only if $s<n+1$; for $1\leq s<n+1$ its
total mass is infinite. Integrating $M_{\lambda_s}(t)^{1/n}/t$ from $r$
to $1$, we obtain the boundary behaviour of the solution:
\[
 -v_{\lambda_s}(r)\asymp
 \begin{cases}
 1-r,&0<s<1,\\
 (1-r)\bigl(\log\frac1{1-r}\bigr)^{1/n},&s=1,\\
 (1-r)^{(n+1-s)/n},&1<s<n+1,
 \end{cases}
 \qquad(r\uparrow1).
\]
\end{example}

The boundary-power model also yields a sharp rate for finite-mass
truncation, uniform in the boundary data.

\begin{proposition}\label{prop:cutoffrate}
Let $1<s<n+1$, let $\lambda_s$ be as in Example~\ref{ex:boundary}, and
for $0<\delta<\frac12$ put
$\lambda_{s,\delta}:=\mathbf 1_{\{|z|\leq1-\delta\}}\lambda_s$. Then
$(\BB^n,\lambda_{s,\delta})$ is $B_{\lambda_{s,\delta}}$-regular, and
there is a constant $C$ depending only on $n$ and $s$ such that, for
every $f\in C(\partial\BB^n)$,
\[
 0\leq u_{f,\lambda_{s,\delta}}-u_{f,\lambda_s}
 \leq C\,\delta^{(n+1-s)/n}\quad\text{on }\overline{\BB^n}.
\]
Moreover, the exponent $(n+1-s)/n$ cannot be increased.
\end{proposition}
\begin{proof}
Since $M_{\lambda_{s,\delta}}\leq M_{\lambda_s}$, the measure
$\lambda_{s,\delta}$ satisfies \eqref{eq:radialcriterion}, and
Theorem~\ref{thm:radial} yields $B_{\lambda_{s,\delta}}$-regularity.
Put $R:=1-\delta$. Proposition~\ref{prop:uniformtails}, applied with
$v=v_{\lambda_s}$, $\mu=\lambda_s$ and $K=\{|z|\leq R\}$, yields the
two-sided estimate with $\epsilon_K=-v_{\lambda_s}(R)$, and
$-v_{\lambda_s}(R)\leq C\delta^{(n+1-s)/n}$ by
Example~\ref{ex:boundary}.

For the optimality of the exponent take $f=0$. Both solutions are
radial, and subtracting the radial formulas we find that
$v_{\lambda_{s,\delta}}-v_{\lambda_s}$ attains its maximum at the
origin, where
\[
 v_{\lambda_{s,\delta}}(0)-v_{\lambda_s}(0)
 =\int_R^1\frac{M_{\lambda_s}(r)^{1/n}-M_{\lambda_s}(R)^{1/n}}r\,dr
 \geq\delta\int_0^1\Bigl(M_{\lambda_s}(1-\delta t)^{1/n}
 -M_{\lambda_s}(1-\delta)^{1/n}\Bigr)dt.
\]
The integrand is nonnegative. By the asymptotics in
Example~\ref{ex:boundary}, after multiplication by $\delta^{(s-1)/n}$
it converges, for every $t\in(0,1]$, to a positive multiple of
$t^{(1-s)/n}-1$. Fatou's lemma therefore yields a constant $c>0$ with
\[
 v_{\lambda_{s,\delta}}(0)-v_{\lambda_s}(0)\geq c\,\delta^{(n+1-s)/n}
\]

for all sufficiently small $\delta$.
\end{proof}

\end{document}